\documentclass[10pt]{amsart}
\usepackage[T1]{fontenc}
\usepackage[utf8]{inputenc}
\usepackage{lmodern}
\usepackage{amsmath,amssymb,amsthm,mathtools}
\usepackage{microtype}
\usepackage{mathrsfs}
\usepackage[hidelinks]{hyperref}
\hypersetup{pdftitle={Normal Connections and Conformal Einstein Defects of Cayley and Coassociative Four-Folds},pdfauthor={Eyup Yalcinkaya},pdfsubject={Cayley geometry and normal curvature},pdfkeywords={Spin(7), G2, Cayley, coassociative, Einstein defect, Dirac operator}}
\numberwithin{equation}{section}
\newtheorem{theorem}{Theorem}[section]
\newtheorem{proposition}[theorem]{Proposition}
\newtheorem{lemma}[theorem]{Lemma}
\newtheorem{corollary}[theorem]{Corollary}
\theoremstyle{definition}

\newtheorem{example}[theorem]{Example}
\theoremstyle{remark}
\newtheorem{remark}[theorem]{Remark}
\newcommand{\Spin}{\operatorname{Spin}}
\newcommand{\Ric}{\operatorname{Ric}}
\newcommand{\tr}{\operatorname{tr}}
\newcommand{\vol}{\operatorname{vol}}

\newcommand{\so}{\mathfrak{so}}
\newcommand{\Id}{\operatorname{Id}}
\newcommand{\R}{\mathbb R}
\newcommand{\T}{\mathbb T}
\newcommand{\E}{\operatorname{Ric}_0}
\newcommand{\owedge}{\mathbin{\bigcirc\mkern-15mu\wedge}}
\newcommand{\Fnu}{F_{A_\nu}}
\newcommand{\AT}{A_T}
\newcommand{\An}{A_\nu}
\newcommand{\cR}{\mathcal R}
\newcommand{\Cdef}{\mathcal C}
\newcommand{\J}{\mathcal J}
\newcommand{\dd}{\,d\vol_g}
\newcommand{\norm}[1]{\left\lVert#1\right\rVert}
\newcommand{\ip}[2]{\left\langle#1,#2\right\rangle}
\title[Conformal Einstein defects of Cayley and coassociative four-folds]{Normal Connections and Conformal Einstein Defects of Cayley and Coassociative Four-Folds}
\author{Ey\"up Yal\c{c}{\i}nkaya}
\address{The Scientific and Technological Research Council of T\"urkiye (T\"UB\.{I}TAK), Ankara, T\"urkiye}
\email{eyup.yalcinkaya@tubitak.gov.tr}
\date{}
\begin{document}
\begin{abstract}
We study the normal half-connection of Cayley four-folds in $\Spin(7)$ manifolds using the Cayley bundle isometry. In the torsion-free case, we derive pointwise and integral identities for the Einstein defect. For locally conformally parallel $\Spin(7)$ structures, we express the anti-self-dual curvature correction in terms of the trace-free tensor $(\bar\nabla\vartheta+\vartheta\otimes\vartheta)0$, where $\vartheta$ is the tangential Lee form, and establish conformal invariance of the normal connection. We prove that a compact Cayley four-fold with flat normal half-connection is Einstein precisely when $\vartheta=0$, with total scalar curvature $6|\vartheta|{L^2}^2$. A Cayley Hopf manifold provides a non-Einstein example with flat normal connection. When the ambient manifold is compact with nonexact Lee form, such four-folds are finitely covered by $S^1\times S^3$. We also obtain analogous results for coassociative four-folds in locally conformally parallel $G_2$ manifolds.
\end{abstract}
\maketitle

\section{Introduction}

The geometry of a Cayley four-fold relates its tangent and normal bundles in a way that is special to dimension four. The mixed component of the Cayley form defines an orientation-reversing isometry between their bundles of self-dual two-forms. This algebraic identification is classical; see Salavessa--Pereira do Vale \cite[Proposition 3.2]{SV}, in the Calabi--Yau setting, and the Cayley connection description of Akbulut--Salur \cite[Section 9]{AS}. For a torsion-free ambient structure the isometry is parallel, so the normal half-connection is identified with the self-dual Levi--Civita connection.

The relation between the latter connection and the Einstein equation is the classical Atiyah--Hitchin--Singer construction \cite{AHS}. Its curvature decomposition gives an interpretation of the trace-free Ricci tensor as one base Hodge component of the normal curvature. That the self-dual part of the normal curvature of a Cayley four-fold is governed by $s$, $W^+$ and $\E$ is observed qualitatively by Karigiannis--Mart\'in-Merch\'an \cite{KMM} in their study of extrinsic geometry of calibrated submanifolds. We first record this consequence with explicit norms and a Chern--Weil energy identity, to fix the normalization for the subsequent torsion calculation.

The main calculation concerns the failure of parallelism when the ambient $\Spin(7)$ structure has torsion. It is measured by a skew-endomorphism-valued one-form $a$. The standard connection-change formula then produces a correction $\mathcal C=d_{A_T}a+a\wedge a$. For locally conformally parallel structures in the sense of Ivanov--Parton--Piccinni \cite{IPP}, namely $d\bar\Omega=\theta\wedge\bar\Omega$ with $d\theta=0$, we compute $a$ explicitly from the tangential Lee form and identify $\mathcal C^-$ \emph{pointwise}, without any Einstein assumption on the local parallel metrics. This yields a global rigidity statement on compact Cayley four-folds and a compact example, the Hopf manifold $S^1\times S^3$, which is not covered by any globally conformal argument.

The classical bundle isometry, the chiral characterization of Einstein metrics, and the connection-change identity are used as established ingredients; they are not claimed as independent new constructions. The new contributions are: the explicit, globally defined formula for the torsion correction in the locally conformally parallel class (Theorem~\ref{thm:lcp}); the resulting rigidity theorem for compact Cayley four-folds with flat normal half-connection (Theorem~\ref{thm:lcp-rigidity}); its analogue for coassociative four-folds in locally conformally parallel $G_2$ manifolds, where the entire normal bundle is controlled (Theorem~\ref{thm:G2-lcp}); a tangency theorem for the Lee field and the resulting classification of closed four-folds with flat normal (half-)connection in compact locally conformally parallel manifolds (Theorems~\ref{thm:tangent} and~\ref{thm:classification}); and examples separating torsion-free and conformally parallel rigidity (Section~\ref{sec:examples}). A short final spinorial section explains why this distinction is not detected by the canonical Dirac zero mode, and shows that in the Cayley case the equality hypothesis of the Dirac eigenvalue rigidity theorems of Hijazi--Zhang and Eker \cite{HZ,Eker} becomes redundant.

Here and below, the superscript $+$ in $\Lambda^2_+\nu^*$ refers to the Hodge star in the normal fibres. By contrast, a superscript $-$ on a curvature two-form denotes its anti-self-dual part in the \emph{base} variables on $M$. These two Hodge decompositions must be distinguished.

Let $\An$ be the connection induced on $\Lambda^2_+\nu^*$, and put $\E=\Ric-(s/4)g$, where $s$ is scalar curvature. For skew endomorphisms of a rank-three Euclidean bundle we use
\begin{equation}\label{eq:norm}
 \ip{U}{V}_{\so(3)}=-\tfrac14\tr(UV).
\end{equation}
The norm of $W^+$ is its Hilbert--Schmidt norm as an operator on $\Lambda^2_+T^*M$; the norm of $\E$ is the ordinary tensor norm.

\begin{proposition}[Classical curvature identities in Cayley form]\label{thm:main}
Let $M^4$ be an oriented Cayley submanifold of a torsion-free $\Spin(7)$ manifold. Then
\begin{align}
 |\Fnu^-|^2&=\tfrac14|\E|^2,\label{eq:main-defect}\\
 |\Fnu^+|^2&=|W^+|^2+\tfrac1{48}s^2.\label{eq:main-plus}
\end{align}
In particular, $M$ is Einstein if and only if $\Fnu^-=0$. If $\Fnu=0$, then $\Ric=0$ and $W^+=0$, so $M$ is locally hyperk\"ahler.

If $M$ is closed, then
\begin{equation}\label{eq:main-energy}
 \int_M|\Fnu|^2\dd
 =2\pi^2\bigl(2\chi(M)+3\tau(M)\bigr)
  +\tfrac12\int_M|\E|^2\dd.
\end{equation}
No spin assumption on $M$ is required.
\end{proposition}

Proposition~\ref{thm:main} replaces flatness of the entire normal connection by a condition on one normal half-connection. Its geometric conclusions do not require a Dirac equality hypothesis. The constants in \eqref{eq:main-defect}--\eqref{eq:main-energy} depend on the explicitly stated normalization \eqref{eq:norm}.

For an arbitrary admissible structure, Theorem~\ref{thm:torsion} expresses the Einstein defect by subtracting $\mathcal C^-$ from the transported normal curvature. Theorem~\ref{thm:conformal} computes the connection difference when $\bar\Omega=e^{4u}\Omega$ and $\Omega$ is torsion-free. In particular, writing $v=u|_M$ and
\[
 S_v=(\nabla_g^2v-dv\otimes dv)_0,
\]
one obtains
\[
 \bar\E=\E-2S_v.
\]
If the initial metric is Einstein, the conformally changed normal half-connection remains self-dual, whereas
\[
 |\bar{\mathcal C}^{-}|_{\bar g}^2
 =e^{-4v}|S_v|_g^2.
\]
This identifies the term preventing normal self-duality from implying Einstein geometry in the presence of conformal torsion.

Section~\ref{sec:lcp} removes the global conformal factor. If $\bar\Omega$ is locally conformally parallel with Lee form $\theta$, put $\vartheta=\tfrac14\theta|_M$, a closed one-form on $M$. Theorem~\ref{thm:lcp} shows, in terms of the induced metric $\bar g$ alone,
\[
 \bar\E=\E^\natural-2(\bar\nabla\vartheta+\vartheta\otimes\vartheta)_0,
 \qquad
 |\E^\natural|_{\bar g}=2|F^-_{\bar A_\nu}|_{\bar g},
\]
where $\E^\natural$ is the globally defined trace-free Ricci tensor of the local parallel metrics, and that $\bar{\mathcal C}^-$ corresponds to $2(\bar\nabla\vartheta+\vartheta\otimes\vartheta)_0$ under a canonical isometry. Theorem~\ref{thm:lcp-rigidity} then states: \emph{if $M$ is compact and connected and its normal half-connection is flat, then $\bar g$ is Einstein if and only if $\vartheta=0$; moreover $\int_M s_{\bar g}=6\|\vartheta\|^2_{L^2}$.} The Hopf manifold $S^1\times S^3\subset S^1\times S^7$ (Section~\ref{sec:hopf}) realizes the nontrivial case with a non-exact Lee form. The globally conformal torus integral is computed in Section~\ref{sec:torus}. Section~\ref{sec:G2} transfers all of this to coassociative four-folds in $G_2$ geometry. There McLean's isometry $\nu\cong\Lambda^2_+T^*M$ involves the whole normal bundle, and $S^1\times S^3\subset S^1\times S^6$ is the corresponding Hopf example. Section~\ref{sec:classification} shows that, for compact ambient manifolds with non-exact Lee form, these Hopf examples are essentially the only possibilities: every closed Cayley or coassociative four-fold with flat normal (half-)connection is a mapping torus of an isometry of a spherical space form $S^3/K$.

\section{The mixed Cayley form and the normal half-connection}

\subsection{Conventions and the algebraic isometry}

An admissible four-form $\Omega$ on an eight-manifold determines a metric and orientation with pointwise stabilizer $\Spin(7)$. Torsion-free means $\widetilde\nabla\Omega=0$, equivalently $d\Omega=0$ for an admissible $\Spin(7)$ form. These conditions imply that the ambient metric has holonomy contained in $\Spin(7)$ \cite{Joyce}. The closed Cayley form is then a calibration in the sense of Harvey--Lawson \cite{HL}. We reserve the term \emph{calibrated} for a closed form, but use \emph{Cayley} for the pointwise condition $\Omega|_M=\vol_g$ even in Section~\ref{sec:torsion}, where torsion is allowed.

Orient $\nu$ by the ambient and Cayley orientations. At every point choose an adapted orthonormal coframe such that
\begin{equation}\label{eq:standard}
\begin{split}
 \Omega={}&e^{1234}+e^{5678}
 +(e^{12}+e^{34})\wedge(e^{56}+e^{78})\\
 &+(e^{13}-e^{24})\wedge(e^{57}-e^{68})
 -(e^{14}+e^{23})\wedge(e^{58}+e^{67}).
\end{split}
\end{equation}
In particular, $\Omega$ has only tangent--normal bidegrees $(4,0)$, $(2,2)$, and $(0,4)$. This is the orientation convention used throughout.

Use the usual metric identification between two-forms and bivectors. Define the mixed pairing $b_\Omega$ by
\[
 b_\Omega(X\wedge Y,U\wedge V)=\Omega(X,Y,U,V),
 \quad X,Y\in TM,\quad U,V\in\nu,
\]
extended bilinearly. On self-dual two-forms set
\begin{equation}\label{eq:J}
 \ip{\J\alpha}{\beta}=\tfrac12 b_\Omega(\alpha,\beta),
 \qquad \alpha\in\Lambda^2_+T^*M,\quad
 \beta\in\Lambda^2_+\nu^*.
\end{equation}
The factor $1/2$ corresponds to the convention $|e^{ij}|=1$.

\begin{lemma}\label{lem:J}
The map $\J$ is a smooth, orientation-reversing fibre isometry. If $\Omega$ is torsion-free, it is parallel for the connections induced by $\nabla^M$ and $\nabla^\perp$.
\end{lemma}
\begin{proof}
For the normalized self-dual bases
\[
 \sigma_1=\tfrac{e^{12}+e^{34}}{\sqrt2},\quad
 \sigma_2=\tfrac{e^{13}-e^{24}}{\sqrt2},\quad
 \sigma_3=\tfrac{e^{14}+e^{23}}{\sqrt2}
\]
and the analogous normal basis $\tau_1,\tau_2,\tau_3$, formula~\eqref{eq:standard} gives
\[
 \J\sigma_1=\tau_1,\qquad
 \J\sigma_2=\tau_2,\qquad
 \J\sigma_3=-\tau_3.
\]
Since \eqref{eq:J} is tensorial, these formulas define a global isometry independently of the adapted frame. The determinant is $-1$.

Let $\nabla^\oplus=\nabla^M\oplus\nabla^\perp$ on $TN|_M$. For tangent $Z$, the difference $\widetilde\nabla_Z-\nabla^\oplus_Z$ exchanges tangent and normal vectors. Its action on $\Omega(X,Y,U,V)$ is therefore a sum of evaluations in bidegree $(3,1)$ or $(1,3)$, all of which vanish by \eqref{eq:standard}. Hence
\begin{equation}\label{eq:mixed-derivative}
 (\nabla_Z b_\Omega)(X\wedge Y,U\wedge V)
 = (\widetilde\nabla_Z\Omega)(X,Y,U,V).
\end{equation}
Both induced connections preserve the fibre Hodge stars. If $\widetilde\nabla\Omega=0$, equations~\eqref{eq:J} and \eqref{eq:mixed-derivative} imply $\nabla\J=0$.
\end{proof}

\begin{remark}
The algebraic identification in Lemma~\ref{lem:J} is the one appearing in \cite[Proposition 3.2]{SV}; the factor in \eqref{eq:J} records our exterior-power normalization. The connection interpretation is consistent with \cite[Section 9]{AS}. The short derivative proof is included to make the torsion correction in Section~\ref{sec:torsion} explicit.
\end{remark}

Let $\AT$ be the Levi--Civita connection on $\Lambda^2_+T^*M$. Parallelism gives the curvature identity
\begin{equation}\label{eq:curvature-conjugation}
 \J^{-1}\Fnu\J=F_{\AT}.
\end{equation}
Conjugation by an orientation-reversing isometry still preserves \eqref{eq:norm}. It acts only on the endomorphism factor and commutes with the base Hodge star.

\subsection{Curvature blocks and normalization}

Fix the curvature-operator convention for which the round four-sphere of sectional curvature $k$ has $\cR=k\Id$ on $\Lambda^2$. The standard decomposition is
\begin{equation}\label{eq:blocks}
 \cR=
 \begin{pmatrix}
 W^++\frac{s}{12}\Id & B\\
 B^* & W^-+\frac{s}{12}\Id
 \end{pmatrix}
 :\Lambda^2_+\oplus\Lambda^2_-\longrightarrow
  \Lambda^2_+\oplus\Lambda^2_-.
\end{equation}
Here $B$ is the block determined by the trace-free Ricci tensor \cite{AHS,Besse}.

\begin{lemma}\label{lem:norms}
With \eqref{eq:norm},
\begin{align}
 |F_{\AT}^-|^2&=|B|^2=\tfrac14|\E|^2,\label{eq:B-norm}\\
 |F_{\AT}^+|^2&=\bigl|W^++\tfrac{s}{12}\Id\bigr|^2
 =|W^+|^2+\tfrac{s^2}{48}.\label{eq:W-norm}
\end{align}
\end{lemma}
\begin{proof}
The infinitesimal action of $\so(4)$ on $\Lambda^2_+$ annihilates $\Lambda^2_-$ and is a homothety on $\Lambda^2_+$. For example, $e^{12}+e^{34}$ has squared norm $2$ and acts on $\Lambda^2_+$ by a skew matrix of Hilbert--Schmidt squared norm $8$. Thus the factor $-\tr(UV)/4$ makes this action an isometry from $\Lambda^2_+$ to $\so(\Lambda^2_+)$. The self-dual and anti-self-dual \emph{base} parts of $F_{\AT}$ are consequently the two blocks in the first row of \eqref{eq:blocks}, with their ordinary operator norms.

For completeness, diagonalize $\E$ with eigenvalues $r_1,r_2,r_3,r_4$ and $\sum r_i=0$. Its contribution to the sectional curvature of the $ij$-plane is $(r_i+r_j)/2$. In the normalized chiral bases, the diagonal entries of $B$ are
\[
 \tfrac{r_1+r_2}{2},\qquad
 \tfrac{r_1+r_3}{2},\qquad
 \tfrac{r_1+r_4}{2}.
\]
Their squared sum is $\frac14\sum_i r_i^2$. Orthogonal invariance proves \eqref{eq:B-norm} for every trace-free symmetric tensor. Since $\tr W^+=0$ and $\dim\Lambda^2_+=3$, the squared norm in \eqref{eq:W-norm} is $|W^+|^2+3(s/12)^2$.
\end{proof}

\section{Einstein rigidity and the normal curvature energy}

\subsection{Local conclusions}

\begin{proof}[Proof of Proposition~\ref{thm:main}: local assertions]
Combine \eqref{eq:curvature-conjugation} with Lemma~\ref{lem:norms}. Since $B=0$ is equivalent to $\E=0$, the connection $\An$ is self-dual exactly when $M$ is Einstein. In dimension four, the contracted Bianchi identity then makes $s$ constant on each connected component.

If $\Fnu=0$, both nonnegative expressions \eqref{eq:main-defect} and \eqref{eq:main-plus} vanish. Thus $\Ric=0$ and $W^+=0$. Equivalently, the connection on $\Lambda^2_+T^*M$ is flat. On a simply connected sufficiently small neighbourhood, a parallel oriented orthonormal frame of this bundle gives three parallel two-forms. Multiplying these forms by $\sqrt2$ yields endomorphisms satisfying the quaternionic relations. They are parallel complex structures, so the metric is locally hyperk\"ahler.
\end{proof}

\begin{corollary}\label{cor:flat}
If a Cayley four-fold in a torsion-free $\Spin(7)$ manifold has flat normal connection, then its induced metric is Ricci-flat and locally hyperk\"ahler. These conclusions hold without compactness, a chosen intrinsic spin structure, or spectral equality.
\end{corollary}
\begin{proof}
Flatness of $\nabla^\perp$ implies flatness of its induced connection $\An$. Apply Proposition~\ref{thm:main}.
\end{proof}

\begin{remark}
Only the half-connection $\An$ is controlled by \eqref{eq:curvature-conjugation}. The other normal half-connection need not be flat. Nor does Corollary~\ref{cor:flat} imply vanishing of $W^-$, vanishing of the second fundamental form, or global hyperk\"ahler holonomy without an additional monodromy condition.
\end{remark}

The opposite base instanton condition has a different meaning:
\[
 \Fnu^+=0\quad\Longleftrightarrow\quad W^+=0\ \text{and}\ s=0.
\]
It does not by itself force $\E=0$. In particular, the signs in a normal instanton statement cannot be suppressed.

\subsection{Energy, topology, and the Einstein defect}

\begin{proposition}\label{prop:energy}
For a closed Cayley four-fold in a torsion-free $\Spin(7)$ manifold, define
\[
 \mathcal E_\nu(M)=\int_M|\Fnu|^2\dd,\qquad
 q(M)=2\chi(M)+3\tau(M).
\]
Then
\begin{align}
 \mathcal E_\nu(M)&=2\pi^2q(M)+\tfrac12\norm{\E}_{L^2}^2,\label{eq:energy}\\
 \mathcal E_\nu(M)&\geq2\pi^2|q(M)|.\label{eq:top-bound}
\end{align}
Equality in \eqref{eq:top-bound} holds precisely when $\Fnu^-=0$ for $q(M)>0$, when $\Fnu^+=0$ for $q(M)<0$, and when $\Fnu=0$ for $q(M)=0$.
\end{proposition}
\begin{proof}
The characteristic-class identity
\[
 p_1(\Lambda^2_+T^*M)=p_1(TM)+2e(TM)
\]
gives $\langle p_1(\Lambda^2_+T^*M),[M]\rangle=q(M)$. The bundle isometry $\J$ identifies this Pontryagin number with that of $\Lambda^2_+\nu^*$. With the trace in the real rank-three representation, Chern--Weil theory and \eqref{eq:norm} give
\begin{equation}\label{eq:chern-weil}
 \int_M\bigl(|\Fnu^+|^2-|\Fnu^-|^2\bigr)\dd
 =-\tfrac14\int_M\tr(\Fnu\wedge\Fnu)
 =2\pi^2q(M).
\end{equation}
Add twice the integral of \eqref{eq:main-defect} to obtain \eqref{eq:energy}. The triangle inequality for the difference of the two nonnegative integrals gives \eqref{eq:top-bound}, with exactly the stated equality cases. Formula~\eqref{eq:energy} also proves the remaining assertion \eqref{eq:main-energy} of Proposition~\ref{thm:main}.
\end{proof}

\begin{corollary}\label{cor:quant}
For closed torsion-free Cayley four-folds,
\[
 \norm{\E}_{L^2}^2
 =2\bigl(\mathcal E_\nu(M)-2\pi^2q(M)\bigr).
\]
In particular, $\mathcal E_\nu(M)\leq2\pi^2q(M)+\varepsilon$ implies $\norm{\E}_{L^2}\leq\sqrt{2\varepsilon}$. If $\Fnu=0$, then $q(M)=0$.
\end{corollary}

This is a curvature-defect estimate, not a compactness theorem. Small $L^2$ trace-free Ricci curvature alone does not provide convergence to an Einstein metric; additional geometric control would be needed.

\section{The correction for ambient torsion}\label{sec:torsion}

We now assume only that $\Omega$ is admissible and that $M$ is pointwise Cayley. The induced metric and the normal orientation still define $\J$, $\AT$, and $\An$. Minimality is not assumed and is not used in this section.

Transport the normal half-connection to $\Lambda^2_+T^*M$ and set
\begin{equation}\label{eq:a}
 \widehat\An=\J^{-1}\An\J=\AT+a,
 \qquad a=\J^{-1}(\nabla\J).
\end{equation}
Here $(\nabla_Z\J)\alpha=\nabla^{\nu,+}_Z(\J\alpha)-\J(\nabla^{T,+}_Z\alpha)$. The isometry property makes $a$ a one-form with values in $\so(\Lambda^2_+T^*M)$. Define
\begin{equation}\label{eq:C}
 \Cdef=d_{\AT}a+a\wedge a,
 \qquad (a\wedge a)(X,Y)=[a(X),a(Y)].
\end{equation}

\begin{theorem}\label{thm:torsion}
For a pointwise Cayley four-fold in an eight-manifold with an admissible $\Spin(7)$ form, the following identities hold:
\begin{align}
 \ip{(\nabla_Z\J)\alpha}{\beta}
 &=\tfrac12(\widetilde\nabla_Z\Omega)(\alpha,\beta),\label{eq:torsion-J}\\
 \J^{-1}\Fnu\J&=F_{\AT}+\Cdef,\label{eq:torsion-F}\\
 |\E|^2&=4\bigl|\J^{-1}\Fnu^-\J-\Cdef^-\bigr|^2.\label{eq:torsion-defect}
\end{align}
In \eqref{eq:torsion-J}, $Z\in TM$, and $\alpha,\beta$ are self-dual tangent and normal bivectors, respectively. Consequently,
\begin{equation}\label{eq:torsion-bound}
 \norm{\E}_{L^2}
 \leq2\norm{\Fnu^-}_{L^2}+2\norm{\Cdef^-}_{L^2}
\end{equation}
whenever the norms are finite. If $M$ is closed, then
\begin{equation}\label{eq:torsion-energy}
 \mathcal E_\nu(M)
 =2\pi^2q(M)+2\norm{F_{\AT}^-+\Cdef^-}_{L^2}^2.
\end{equation}
In particular, if $\Fnu^-=0$, then $M$ is Einstein if and only if $\Cdef^-=0$.
\end{theorem}
\begin{proof}
The vanishing of the odd bidegrees of $\Omega$ is algebraic and remains valid with torsion. Thus the argument for \eqref{eq:mixed-derivative} proves \eqref{eq:torsion-J} without assuming $\widetilde\nabla\Omega=0$. It also shows why no second fundamental form appears in this first derivative.

The curvature transformation formula for two connections differing by $a$ is
\[
 F_{\AT+a}=F_{\AT}+d_{\AT}a+a\wedge a.
\]
This proves \eqref{eq:torsion-F}. Take its anti-self-dual base part and use Lemma~\ref{lem:norms}; this lemma concerns the induced four-dimensional metric and requires no ambient torsion assumption. Equation~\eqref{eq:torsion-defect} follows, and the $L^2$ triangle inequality gives \eqref{eq:torsion-bound}.

Finally, the algebraic bundle isometry still gives equality of the Pontryagin classes. Formula~\eqref{eq:chern-weil} therefore remains true. Add $2\norm{\Fnu^-}_{L^2}^2$ and use \eqref{eq:torsion-F} to obtain \eqref{eq:torsion-energy}. The last assertion follows directly from \eqref{eq:torsion-defect}.
\end{proof}

\begin{remark}\label{rem:torsion-limits}
The correction is expressed in terms of the explicitly defined one-form $a$. Bounding $\Cdef$ solely by a chosen ambient intrinsic-torsion tensor requires estimating $d_{\AT}a$, and therefore derivatives of torsion and its interaction with the immersion. No such bound is assumed in Theorem~\ref{thm:torsion}. In the torsion-free case, $a=0$ and all the formulas reduce to Section~3.
\end{remark}

\section{Explicit conformal correction}\label{sec:conformal}

Let $(N,g_N,\Omega)$ be torsion-free and $M$ Cayley, with induced metric $g$. For $u\in C^\infty(N)$ set
\[
 \bar g_N=e^{2u}g_N,\qquad \bar\Omega=e^{4u}\Omega,
 \qquad v=u|_M,\qquad \bar g=e^{2v}g.
\]
Then $M$ remains pointwise Cayley and $d\bar\Omega=4du\wedge\bar\Omega$. We call $4du$ the Lee form in this conformally torsion-free situation. The formulas below do not assume that the normal derivatives of $u$ vanish.

Multiplication of covariant two-forms by $e^{2v}$ defines isometries $I_T$ and $I_\nu$ from the old tangent and normal self-dual bundles to the new ones. The Hodge star on two-forms in four dimensions is conformally invariant, and the mixed pairing gives
\begin{equation}\label{eq:conformal-J}
 \bar\J I_T=I_\nu\J.
\end{equation}
All connections in the next statement are transported back by these isometries. Let $\rho_+$ be the infinitesimal action of $\so(TM)$ on covariant self-dual two-forms, namely
\[
 (\rho_+(L)\alpha)(Y,Z)=-\alpha(LY,Z)-\alpha(Y,LZ).
\]
Define
\begin{equation}\label{eq:ell}
 b_XY=dv(Y)X-g(X,Y)\operatorname{grad}_g v,
 \qquad \ell_v(X)=\rho_+(b_X).
\end{equation}
Each $b_X$ is skew-adjoint. In particular, $\ell_v$ depends only on the tangential Lee form $4dv$.

\begin{theorem}\label{thm:conformal}
With the preceding identifications, the following formulas hold:
\begin{align}
 I_\nu^{-1}\bar A_\nu I_\nu&=A_\nu,
 &I_T^{-1}\bar A_T I_T&=A_T+\ell_v,\label{eq:conformal-connections}\\
 \bar a&=-\ell_v,
 &\bar{\mathcal C}&=-d_{A_T}\ell_v-\ell_v\wedge\ell_v.\label{eq:conformal-C}
\end{align}
Here $\bar a$ and $\bar{\mathcal C}$ denote the torsion quantities of Section~\ref{sec:torsion}, transported by $I_T$. Define the trace-free tensor
\[
 S_v=\nabla_g^2v-dv\otimes dv
 -\frac14(\Delta_gv-|dv|_g^2)g.
\]
Then, as covariant two-tensors,
\begin{equation}\label{eq:conformal-E}
 \bar\E=\E-2S_v.
\end{equation}
If $M$ is closed, its normal half-connection energy is conformally invariant:
\begin{equation}\label{eq:conformal-energy}
 \int_M|F_{\bar A_\nu}|_{\bar g}^2\,d\vol_{\bar g}
 =\int_M|F_{A_\nu}|_g^2\,d\vol_g.
\end{equation}
If $g$ is Einstein, then $F_{\bar A_\nu}^{-}=0$ and
\begin{equation}\label{eq:conformal-Cnorm}
 |\bar{\mathcal C}^{-}|_{\bar g}^2
 =\frac14|\bar\E|_{\bar g}^2
 =e^{-4v}|S_v|_g^2.
\end{equation}
Consequently, in this Einstein initial case, $\bar g$ is Einstein if and only if $S_v=0$.
\end{theorem}
\begin{proof}
The conformal Levi--Civita formula is
\[
 \bar\nabla_XY=\widetilde\nabla_XY+du(X)Y+du(Y)X-g_N(X,Y)\operatorname{grad}_{g_N}u.
\]
If $X$ is tangent and $U$ normal, its normal component gives
\[
 \bar\nabla_X^\perp(e^{-u}U)=e^{-u}\nabla_X^\perp U.
\]
The term $du(U)X$ is tangent, so no restriction on the normal differential is needed. This proves the first formula in \eqref{eq:conformal-connections}. Applying the same calculation to a tangent vector $Y$ and projecting tangentially gives
\[
 \bar\nabla^M_X(e^{-v}Y)=e^{-v}(\nabla^M_XY+b_XY).
\]
Passing to self-dual covariant two-forms proves the second formula.

The original Cayley isometry is parallel. Combining \eqref{eq:conformal-J} and \eqref{eq:conformal-connections} therefore gives $\bar a=-\ell_v$. The torsion correction uses the new tangent connection, hence
\[
 \bar{\mathcal C}
 =d_{A_T+\ell_v}(-\ell_v)+(-\ell_v)\wedge(-\ell_v)
 =-d_{A_T}\ell_v-\ell_v\wedge\ell_v.
\]
This proves \eqref{eq:conformal-C}, including the sign of its quadratic term.

The conformal Ricci formula in dimension four \cite{Besse} is
\[
 \Ric_{\bar g}=\Ric_g-2\nabla_g^2v+2dv\otimes dv
 -(\Delta_gv+2|dv|_g^2)g.
\]
Taking its trace-free part gives \eqref{eq:conformal-E}; the trace-free projection of a covariant two-tensor is the same for conformally related metrics. The normal connection is unchanged under the indicated isometry, and the base two-form norm scales by $e^{-4v}$ while volume scales by $e^{4v}$. This proves \eqref{eq:conformal-energy}.

If $g$ is Einstein, Proposition~\ref{thm:main} gives $F_{A_\nu}^-=0$. Conformal invariance of the base Hodge star and \eqref{eq:conformal-connections} imply $F_{\bar A_\nu}^-=0$. Theorem~\ref{thm:torsion} and \eqref{eq:conformal-E} now give \eqref{eq:conformal-Cnorm}.
\end{proof}

\begin{corollary}\label{cor:compact-conformal}
Suppose $M$ is connected and closed, and $F_{A_\nu}=0$ for its original torsion-free Cayley structure. Every ambient conformal change above preserves flatness of the normal half-connection. Its induced metric $e^{2v}g$ is Einstein if and only if $v$ is constant. Furthermore,
\begin{equation}\label{eq:compact-defect}
 \int_M|\bar\E|_{\bar g}^2\,d\vol_{\bar g}
 =4\int_M|S_v|_g^2\,d\vol_g.
\end{equation}
\end{corollary}
\begin{proof}
The original metric is Ricci-flat by Proposition~\ref{thm:main}. Formula \eqref{eq:conformal-connections} preserves normal half-flatness, and \eqref{eq:conformal-E} gives \eqref{eq:compact-defect}. Put $f=e^{-v}>0$. Then
\[
 (\nabla_g^2f)_0=-fS_v.
\]
Thus an Einstein rescaling has $(\nabla_g^2f)_0=0$. On a closed Ricci-flat four-manifold, the integrated Bochner identity gives
\[
 \int_M|(\nabla_g^2f)_0|^2\,d\vol_g
 =\frac34\int_M(\Delta_g f)^2\,d\vol_g.
\]
It follows that $\Delta_g f=0$, and connectedness makes $f$, hence $v$, constant. The converse is immediate.
\end{proof}

\begin{remark}
The equation $S_v=0$ is the standard conformally Einstein equation when the initial metric is Einstein; it is not peculiar to Cayley geometry. Its role here is to identify the precise torsion correction of the induced normal half-connection. The compactness assumption in Corollary~\ref{cor:compact-conformal} is essential for its constancy conclusion. The normal-flat conformal examples are not counterexamples to any torsion-free theorem.
\end{remark}

\section{Locally conformally parallel structures}\label{sec:lcp}

A $\Spin(7)$ form $\bar\Omega$ on $N$ is \emph{locally conformally parallel} if
\begin{equation}\label{eq:lcp}
 d\bar\Omega=\theta\wedge\bar\Omega,\qquad d\theta=0,
\end{equation}
for a one-form $\theta$, the Lee form \cite{IPP}. On a simply connected open set $U$ write $\theta=4\,du_U$. Then $\Omega_U=e^{-4u_U}\bar\Omega$ is closed, hence torsion-free, with metric $g_U=e^{-2u_U}\bar g_N$. Different choices of $u_U$ differ by constants, so the local parallel metrics are well defined up to constant homotheties. Section~\ref{sec:conformal} applies on each $U$ with $(\Omega,u)=(\Omega_U,u_U)$. Compact examples are the mapping tori of nearly parallel $G_2$ manifolds, in particular the Hopf manifold $S^1\times S^7$ \cite{IPP}. Locally conformal $\Spin(7)$ geometry is also the setting of \cite{Y-lc}.

Let $M\subset N$ be pointwise Cayley for $\bar\Omega$, with induced metric $\bar g$. Since the Cayley condition is conformally invariant, $M\cap U$ is Cayley, hence calibrated and minimal, for $\Omega_U$. Put
\[
 \vartheta=\tfrac14\,\theta|_{TM},\qquad d\vartheta=0,
\]
the \emph{tangential Lee form}; locally $\vartheta=dv_U$ with $v_U=u_U|_M$.

To state the next result without choosing a local scale, introduce two globally defined objects. First, the trace-free Ricci tensor of a metric, viewed as a covariant two-tensor, is unchanged by constant rescaling. Hence the tensors $\E(g_U|_M)$ patch to a global section $\E^\natural$ of $\operatorname{Sym}^2_0T^*M$. Likewise $s^\natural=e^{-2v_U}s(g_U|_M)$ is a global function. Second, for a metric $g$ on $M$ let
\[
 \Phi_g:\operatorname{Sym}^2_0T^*M\longrightarrow
 \Lambda^2_-T^*M\otimes\so(\Lambda^2_+T^*M)
\]
send $h$ to the anti-self-dual base part of the $\so(\Lambda^2_+)$-valued two-form $(X,Y)\mapsto\rho_+\bigl(\tfrac12(h\owedge g)(X,Y)\bigr)$, where $\owedge$ is the Kulkarni--Nomizu product and the $(0,4)$-tensor is turned into an endomorphism with $g$. The proof of Lemma~\ref{lem:norms} shows
\begin{equation}\label{eq:Phi}
 F^-_{A_T}=\Phi_g(\E(g)),\qquad |\Phi_g(h)|_g=\tfrac12|h|_g.
\end{equation}
For $\bar g=e^{2v}g$ one has $h\owedge\bar g=e^{2v}h\owedge g$ and $\bar g^{-1}=e^{-2v}g^{-1}$, so the endomorphism is unchanged; since $\rho_+$ and $\Lambda^2_\pm$ are conformally invariant,
\begin{equation}\label{eq:Phi-conf}
 \Phi_{e^{2v}g}=\Phi_g.
\end{equation}
Moreover $I_T$ is multiplication by $e^{2v}$ on one and the same bundle $\Lambda^2_+T^*M$, so conjugation by $I_T$ acts trivially on endomorphisms.

\begin{theorem}\label{thm:lcp}
Let $M$ be a pointwise Cayley four-fold in a locally conformally parallel $\Spin(7)$ manifold, with induced metric $\bar g$ and tangential Lee form $\vartheta$. Then, globally on $M$:
\begin{enumerate}
\item[(i)] $\bar\J^{-1}F^-_{\bar A_\nu}\bar\J=\Phi_{\bar g}(\E^\natural)$ and $|\E^\natural|_{\bar g}=2|F^-_{\bar A_\nu}|_{\bar g}$; moreover $|F^+_{\bar A_\nu}|_{\bar g}^2=|W^+_{\bar g}|_{\bar g}^2+\tfrac1{48}(s^\natural)^2$.
\item[(ii)] The trace-free Ricci tensor and scalar curvature of $\bar g$ are
\begin{align}
 \E(\bar g)&=\E^\natural-2\bigl(\bar\nabla\vartheta+\vartheta\otimes\vartheta\bigr)_0,\label{eq:lcp-E}\\
 s_{\bar g}&=s^\natural+6|\vartheta|_{\bar g}^2-6\operatorname{div}_{\bar g}\vartheta.\label{eq:lcp-s}
\end{align}
\item[(iii)] The anti-self-dual torsion correction is
\begin{equation}\label{eq:lcp-C}
 \bar{\mathcal C}^-=2\,\Phi_{\bar g}\bigl((\bar\nabla\vartheta+\vartheta\otimes\vartheta)_0\bigr),
 \qquad
 |\bar{\mathcal C}^-|_{\bar g}=\bigl|(\bar\nabla\vartheta+\vartheta\otimes\vartheta)_0\bigr|_{\bar g}.
\end{equation}
\item[(iv)] If $M$ is closed, then
\begin{equation}\label{eq:lcp-energy}
 \int_M|F_{\bar A_\nu}|^2_{\bar g}\,d\vol_{\bar g}
 =2\pi^2q(M)+\tfrac12\int_M|\E^\natural|^2_{\bar g}\,d\vol_{\bar g}.
\end{equation}
\end{enumerate}
\end{theorem}
\begin{proof}
All statements are local except (iv), so fix $U$ and write $g_0=g_U|_M=e^{-2v}\bar g$, $v=v_U$. By \eqref{eq:conformal-connections}, $\bar A_\nu$ is identified with $A_\nu^{g_0}$ through $I_\nu$, and by \eqref{eq:conformal-J} and \eqref{eq:curvature-conjugation} the transported curvature is $F_{A_T^{g_0}}$. Taking anti-self-dual parts and using \eqref{eq:Phi}, \eqref{eq:Phi-conf} gives the first formula in (i). The norm identity follows from \eqref{eq:Phi} for $\bar g$. For the self-dual part, $|F^+_{A_\nu^{g_0}}|^2_{g_0}=|W^+_{g_0}|^2_{g_0}+s_{g_0}^2/48$ by Proposition~\ref{thm:main}; two-form norms scale by $e^{-4v}$, the Weyl tensor is conformally invariant, and $e^{-4v}s_{g_0}^2=(s^\natural)^2$.

For (ii), apply \eqref{eq:conformal-E} with the roles of the metrics exchanged: $g_0=e^{2w}\bar g$ with $w=-v$, so
\[
 \E(g_0)=\E(\bar g)-2\bigl(\bar\nabla^2w-dw\otimes dw\bigr)_0
 =\E(\bar g)+2\bigl(\bar\nabla\vartheta+\vartheta\otimes\vartheta\bigr)_0 .
\]
Since $\vartheta$ is closed, $\bar\nabla\vartheta$ is symmetric. This is \eqref{eq:lcp-E}. The four-dimensional scalar curvature formula $s_{\bar g}=e^{-2v}\bigl(s_{g_0}-6\Delta_{g_0}v-6|dv|^2_{g_0}\bigr)$, together with $\Delta_{g_0}v=e^{2v}(\Delta_{\bar g}v-2|dv|^2_{\bar g})$, gives \eqref{eq:lcp-s}.

For (iii), Theorem~\ref{thm:torsion} gives $\bar{\mathcal C}^-=\bar\J^{-1}F^-_{\bar A_\nu}\bar\J-F^-_{\bar A_T}$. By (i) and \eqref{eq:Phi} for $\bar g$ this equals $\Phi_{\bar g}(\E^\natural-\E(\bar g))$, and \eqref{eq:lcp-E} gives \eqref{eq:lcp-C}.

Finally, (iv) follows from \eqref{eq:chern-weil}, which holds for any admissible structure, and $\int|F^-_{\bar A_\nu}|^2=\tfrac14\int|\E^\natural|^2$.
\end{proof}

\begin{remark}
If $\theta=4du$ is exact and $g=e^{-2v}\bar g$ is Einstein, then $\E^\natural=0$ and \eqref{eq:lcp-C} recovers \eqref{eq:conformal-Cnorm}: indeed comparing \eqref{eq:conformal-E} with \eqref{eq:lcp-E} gives $(\bar\nabla\vartheta+\vartheta\otimes\vartheta)_0=S_v$ as covariant tensors, and $|\cdot|_{\bar g}=e^{-2v}|\cdot|_g$. Theorem~\ref{thm:lcp} is however stronger even in the exact case: \eqref{eq:lcp-C} is a pointwise identity which requires no Einstein assumption, and it is written entirely in terms of the induced geometry $(\bar g,\vartheta)$.
\end{remark}

\begin{theorem}\label{thm:lcp-rigidity}
Let $M$ be a closed connected Cayley four-fold in a locally conformally parallel $\Spin(7)$ manifold, and assume that its normal half-connection is flat, $F_{\bar A_\nu}=0$. Then
\begin{equation}\label{eq:lcp-integrals}
\begin{aligned}
 \int_M s_{\bar g}\,d\vol_{\bar g}&=6\int_M|\vartheta|^2_{\bar g}\,d\vol_{\bar g},\\
 \int_M|\E(\bar g)|^2\,d\vol_{\bar g}&=4\int_M\bigl|(\bar\nabla\vartheta+\vartheta\otimes\vartheta)_0\bigr|^2_{\bar g}\,d\vol_{\bar g}.
\end{aligned}
\end{equation}
Moreover the following are equivalent: (a) $\bar g$ is Einstein; (b) $\vartheta=0$; (c) $\int_M s_{\bar g}\le0$. In that case $\bar g$ is Ricci-flat and locally hyperk\"ahler.
\end{theorem}
\begin{proof}
By Theorem~\ref{thm:lcp}(i), $F_{\bar A_\nu}=0$ gives $\E^\natural=0$ and $s^\natural=0$, so \eqref{eq:lcp-E} and \eqref{eq:lcp-s} give \eqref{eq:lcp-integrals} after integrating the divergence. Hence (b)$\Leftrightarrow$(c). If $\vartheta=0$, then $\bar g$ is locally homothetic to the local metrics $g_U|_M$, which are Ricci-flat and locally hyperk\"ahler by Proposition~\ref{thm:main}; this gives (b)$\Rightarrow$(a).

Assume (a). Let $\pi:\widetilde M\to M$ be the universal cover, write $\pi^*\vartheta=d\tilde v$ and $f=e^{-\tilde v}>0$. The metric $g_0=f^2\pi^*\bar g$ is Ricci-flat, since locally it is a constant multiple of $g_U|_M$. Writing $\pi^*\bar g=f^{-2}g_0$, the conformal Ricci formula gives $\E(\bar g)=2f^{-1}(\nabla_{g_0}^2f)_0$, so (a) means $\nabla_{g_0}^2f=\frac14(\Delta_{g_0}f)g_0$. Taking the divergence and using $\Ric_{g_0}=0$ yields $\frac34\,d(\Delta_{g_0}f)=0$. Thus $\nabla^2_{g_0}f=c\,g_0$ for a constant $c$. The conformal change formula for Hessians, with $df=-f\,\pi^*\vartheta$, turns this into
\[
 -\bar\nabla\vartheta-\vartheta\otimes\vartheta+|\vartheta|^2_{\bar g}\,\bar g=c f\,\bar g
\]
on $\widetilde M$, hence $3|\vartheta|^2_{\bar g}-\operatorname{div}_{\bar g}\vartheta=4cf$. The left-hand side is a function on $M$. If $c\neq0$, then $f$ descends to $M$, so $g_0$ is a metric on the closed manifold $M$ with $\Delta_{g_0}f=4c$; integration gives $c=0$, a contradiction. Hence $c=0$, and integrating $3|\vartheta|^2=\operatorname{div}\vartheta$ over $M$ gives $\vartheta=0$.
\end{proof}

\begin{remark}
Theorem~\ref{thm:lcp-rigidity} contains Corollary~\ref{cor:compact-conformal}: when $\theta$ is exact, $\vartheta=dv$ vanishes precisely when $v$ is constant. Its new content is the non-exact case, where $M$ need not carry any Ricci-flat metric at all; see Section~\ref{sec:hopf}. The inequality $\int_Ms_{\bar g}\geq0$ is a sign constraint valid for all compact Cayley four-folds with flat normal half-connection in this class.
\end{remark}

\section{Coassociative four-folds in locally conformally parallel \texorpdfstring{$G_2$}{G2} manifolds}\label{sec:G2}

The arguments of Sections~\ref{sec:torsion}--\ref{sec:lcp} use only three inputs: an algebraic isometry between a normal bundle and $\Lambda^2_+T^*M$ whose derivative sees only the ambient intrinsic torsion; the conformal invariance of the normal connection; and the torsion-free identity of Proposition~\ref{thm:main}. All three hold for coassociative four-folds in $G_2$ geometry. In fact the identification is now with the \emph{whole} normal bundle, so the natural hypothesis is flatness of the normal bundle itself.

\subsection{The coassociative isometry}
A $G_2$ structure on a seven-manifold is a three-form $\varphi$ which, in a suitable orthonormal coframe, reads
\begin{equation}\label{eq:G2standard}
 \varphi=e^{123}+e^{145}+e^{167}+e^{246}-e^{257}-e^{347}-e^{356},
\end{equation}
with $\psi=*\varphi=e^{4567}+e^{2367}+e^{2345}+e^{1357}-e^{1346}-e^{1256}-e^{1247}$. It is torsion-free if $d\varphi=0$ and $d\psi=0$; the metric then has holonomy in $G_2$ \cite{Joyce}. A four-dimensional submanifold $M$ is \emph{coassociative} if $\varphi|_M=0$; we orient it by $\psi|_M=\vol_g$. At each point an adapted coframe can be chosen with $TM=\langle e_4,\dots,e_7\rangle$ and $\nu=\langle e_1,e_2,e_3\rangle$. Then \eqref{eq:G2standard} shows that $\varphi$ has tangent--normal bidegrees $(2,1)$ and $(0,3)$ only.

Define $j:\nu\to\Lambda^2T^*M$ by
\begin{equation}\label{eq:j}
 j(U)=\tfrac1{\sqrt2}\,(\iota_U\varphi)|_{TM}.
\end{equation}
In the adapted frame,
\[
 j(e_1)=\tfrac{e^{45}+e^{67}}{\sqrt2},\quad
 j(e_2)=\tfrac{e^{46}-e^{57}}{\sqrt2},\quad
 j(e_3)=-\tfrac{e^{47}+e^{56}}{\sqrt2},
\]
an orthonormal basis of $\Lambda^2_+T^*M$. Hence $j$ is a fibre isometry $\nu\cong\Lambda^2_+T^*M$; this is McLean's identification \cite{McLean}. Let $\nabla^\perp$ be the normal connection and $A_T$ the Levi--Civita connection on $\Lambda^2_+T^*M$.

\begin{lemma}\label{lem:j}
For $Z\in TM$ and $U\in\nu$,
\begin{equation}\label{eq:j-derivative}
 (\nabla_Zj)(U)=\tfrac1{\sqrt2}\,\bigl(\iota_U\widetilde\nabla_Z\varphi\bigr)|_{TM},
\end{equation}
where $(\nabla_Zj)(U)=\nabla^{T,+}_Z(jU)-j(\nabla^\perp_ZU)$. In particular $j$ is parallel when $\varphi$ is torsion-free, and then $j^{-1}F_{A_T}j=F_{\nabla^\perp}$.
\end{lemma}
\begin{proof}
As in Lemma~\ref{lem:J}, $\widetilde\nabla_Z-\nabla^\oplus_Z$ exchanges tangent and normal vectors. Applied to $\varphi(U,X,Y)$ with $X,Y$ tangent, it produces evaluations of $\varphi$ in bidegrees $(3,0)$ and $(1,2)$, which vanish. This gives \eqref{eq:j-derivative}, and the rest follows.
\end{proof}

Using the norm \eqref{eq:norm} on $\so(\nu)$, Lemma~\ref{lem:norms} gives the coassociative version of Propositions~\ref{thm:main} and~\ref{prop:energy}.

\begin{proposition}\label{prop:G2}
Let $M^4$ be a coassociative submanifold of a torsion-free $G_2$ manifold. Then
\[
 |F^-_{\nabla^\perp}|^2=\tfrac14|\E|^2,\qquad
 |F^+_{\nabla^\perp}|^2=|W^+|^2+\tfrac1{48}s^2 .
\]
Thus $M$ is Einstein if and only if $F^-_{\nabla^\perp}=0$, and if the normal bundle is flat then $M$ is Ricci-flat and locally hyperk\"ahler. If $M$ is closed, then $\langle p_1(\nu),[M]\rangle=q(M)$ and
\[
 \int_M|F_{\nabla^\perp}|^2\dd=2\pi^2q(M)+\tfrac12\int_M|\E|^2\dd .
\]
\end{proposition}

That the normal curvature of a coassociative four-fold is governed by $s$, $W^+$ and $\E$ is also observed in \cite{KMM}. For a general $G_2$ structure with $M$ pointwise coassociative, set $a=j^{-1}(\nabla j)\in\Omega^1(M;\so(\Lambda^2_+))$ after transport, and $\Cdef=d_{A_T}a+a\wedge a$. Theorem~\ref{thm:torsion} then holds verbatim with $\J$ replaced by $j$ and $A_\nu$ by $\nabla^\perp$. Its proof uses only \eqref{eq:j-derivative} and the connection-change formula.

\subsection{Locally conformally parallel \texorpdfstring{$G_2$}{G2} structures}
A $G_2$ structure is locally conformally parallel \cite{IPP} if
\[
 d\varphi=\theta\wedge\varphi,\qquad d\psi=\tfrac43\,\theta\wedge\psi,\qquad d\theta=0 .
\]
On a simply connected open set write $\theta=3\,du_U$. Then $\varphi_U=e^{-3u_U}\varphi$ and $\psi_U=e^{-4u_U}\psi$ are closed, so $\varphi_U$ is torsion-free with metric $g_U=e^{-2u_U}g_N$. Compact examples are the mapping tori of compact nearly K\"ahler six-manifolds, in particular $S^1\times S^6$ \cite{IPP}. The coassociative condition is conformally invariant. For $M$ coassociative put
\[
 \vartheta=\tfrac13\,\theta|_{TM},\qquad d\vartheta=0,
\]
so that locally $\vartheta=dv_U$ with $v_U=u_U|_M$.

\begin{theorem}\label{thm:G2-lcp}
Let $M$ be a pointwise coassociative four-fold in a locally conformally parallel $G_2$ manifold, with induced metric $\bar g$ and tangential Lee form $\vartheta$. Define $\E^\natural$ and $s^\natural$ from the local parallel metrics as in Section~\ref{sec:lcp}. Then statements (i)--(iv) of Theorem~\ref{thm:lcp} hold with $\bar\J$ replaced by $\bar j$ and $\bar A_\nu$ by the normal connection $\bar\nabla^\perp$. In particular
\begin{align*}
 \E(\bar g)&=\E^\natural-2\bigl(\bar\nabla\vartheta+\vartheta\otimes\vartheta\bigr)_0,
 \qquad |\E^\natural|_{\bar g}=2|F^-_{\bar\nabla^\perp}|_{\bar g},\\
 s_{\bar g}&=s^\natural+6|\vartheta|^2_{\bar g}-6\operatorname{div}_{\bar g}\vartheta,
 \qquad |\bar{\mathcal C}^-|_{\bar g}=\bigl|(\bar\nabla\vartheta+\vartheta\otimes\vartheta)_0\bigr|_{\bar g}.
\end{align*}
If moreover $M$ is closed and connected and its normal bundle is flat, then $\int_Ms_{\bar g}=6\|\vartheta\|^2_{L^2}$, and $\bar g$ is Einstein if and only if $\vartheta=0$, in which case it is Ricci-flat and locally hyperk\"ahler.
\end{theorem}
\begin{proof}
Fix $U$, let $g_0=e^{-2v}\bar g$ with $v=v_U$, and let $I_\nu,I_T$ be as in Section~\ref{sec:conformal}. The first formula in the proof of Theorem~\ref{thm:conformal} does not depend on the codimension, so $\bar\nabla^\perp(e^{-u}U)=e^{-u}\nabla^\perp U$, and $I_\nu$ identifies $\bar\nabla^\perp$ with the normal connection of $g_U$. From \eqref{eq:j} with $\bar\varphi=e^{3u}\varphi_U$,
\[
 \bar j(e^{-u}U)=\tfrac1{\sqrt2}\bigl(\iota_{e^{-u}U}e^{3u}\varphi_U\bigr)|_{TM}=e^{2v}j(U),
 \qquad\text{that is,}\qquad \bar jI_\nu=I_Tj .
\]
This replaces \eqref{eq:conformal-J}. The tangential formula in the proof of Theorem~\ref{thm:conformal} is intrinsic to $M$. Hence $\bar a=-\ell_v$ and \eqref{eq:conformal-C} hold unchanged, and Proposition~\ref{prop:G2} replaces Proposition~\ref{thm:main} in the local identity. The proofs of Theorems~\ref{thm:lcp} and~\ref{thm:lcp-rigidity} now apply word for word.
\end{proof}

\begin{example}[The $G_2$ Hopf manifold]\label{ex:G2-hopf}
Let $\Gamma\cong\mathbb Z$ be generated by $x\mapsto e^Tx$ on $\R^7\setminus\{0\}$ with the flat structure \eqref{eq:G2standard}. With $t=\log|x|$, the structure $\bar g_N=dt^2+g_{S^6}$, $\bar\varphi=|x|^{-3}\varphi_0$ descends to $S^1\times S^6$. It satisfies $d\bar\varphi=-3\,dt\wedge\bar\varphi$, so its Lee form is $\theta=-3\,dt$. The coassociative plane $\langle e_4,\dots,e_7\rangle$ gives
\[
 M=\bigl(\langle e_4,\dots,e_7\rangle\setminus\{0\}\bigr)/\Gamma\cong S^1\times S^3,
 \qquad \bar g=dt^2+g_{S^3},\qquad \vartheta=-dt .
\]
As in Section~\ref{sec:hopf}, the fields $|x|\,e_A$, $A=1,2,3$, form a global parallel normal frame, so the normal bundle is flat with trivial holonomy. Nevertheless $\E(\bar g)=-2(dt\otimes dt)_0\neq0$, $s_{\bar g}=6$, $\int_M|\E(\bar g)|^2=6\pi^2T$ and $\int_Ms_{\bar g}=12\pi^2T=6\|\vartheta\|^2_{L^2}$. More generally, a cone in $\R^7$ is coassociative exactly when its link is a Lagrangian submanifold $L^3$ of the nearly K\"ahler $S^6$ \cite{Lotay-S6}, and such $L$ are minimal \cite{Ejiri}. Thus $S^1\times L\subset S^1\times S^6$ is a compact coassociative four-fold. As in the remark following Section~\ref{sec:hopf}, the Gauss equation $s_L=6-|\mathrm{II}_L|^2$ shows that its normal bundle can be flat only when $L$ is totally geodesic.
\end{example}

\begin{remark}
In the Cayley case only the half-connection $A_\nu$ on $\Lambda^2_+\nu^*$ is controlled. In the coassociative case Theorem~\ref{thm:G2-lcp} applies to the entire normal connection. Consequently, for coassociative four-folds in a torsion-free $G_2$ manifold, flatness of the normal bundle is equivalent to Ricci-flatness together with $W^+=0$. In the locally conformally parallel case, flatness of the normal bundle forces Einstein geometry exactly when the tangential Lee form vanishes.
\end{remark}

\section{Classification in compact locally conformally parallel manifolds}\label{sec:classification}

We now assume that the ambient manifold $N$ is compact and that the Lee form $\theta$ is not exact. Cayley and coassociative submanifolds, compactness, and flatness of the normal (half-)connection are all conformally invariant. We may therefore replace the structure by any conformally related one. By Gauduchon's theorem \cite{Gauduchon} there is a metric in the conformal class whose Lee form is coclosed. For this \emph{Gauduchon gauge}, Ivanov--Parton--Piccinni prove that the Lee form is parallel \cite[Propositions 3.3 and 3.10]{IPP}. Since $\theta$ is not exact, it is nonzero, so $|\theta|$ is a positive constant. Let $X=\theta^\sharp/|\theta|$ be the unit Lee field. Locally $\bar g_N=dt^2+g_Y$ with $X=\partial_t$, and $g_U=e^{2t}\bar g_N=dr^2+r^2g_Y$, $r=e^t$, is a Ricci-flat cone over a nearly parallel $G_2$ (respectively nearly K\"ahler) manifold $Y$ \cite{IPP}.

\begin{lemma}\label{lem:H}
Let $M$ be a Cayley four-fold in a locally conformally parallel $\Spin(7)$ manifold, or a coassociative four-fold in a locally conformally parallel $G_2$ manifold. Then its mean curvature vector with respect to $\bar g$ is
\[
 \bar H=-c\,(\theta^\sharp)^\perp,\qquad c=1\ \text{(Cayley)},\quad c=\tfrac43\ \text{(coassociative)}.
\]
\end{lemma}
\begin{proof}
Locally $\bar g_N=e^{2u}g_U$ with $\theta=4du$, respectively $\theta=3du$, and $M$ is calibrated, hence minimal, for $g_U$. The normal part of the conformal Levi--Civita formula gives $\mathrm{II}_{\bar g}=\mathrm{II}_{g_U}-g_U(\cdot,\cdot)(\operatorname{grad}_{g_U}u)^\perp$. Taking the $\bar g$-trace yields $\bar H=-4(\operatorname{grad}_{\bar g}u)^\perp$.
\end{proof}

\begin{theorem}\label{thm:tangent}
Let $N$ be a compact locally conformally parallel $\Spin(7)$ (respectively $G_2$) manifold with non-exact Lee form, in the Gauduchon gauge. Let $M\subset N$ be a closed connected Cayley (respectively coassociative) four-fold. Then:
\begin{enumerate}
\item[(i)] The Lee field $X$ is tangent to $M$, and it is parallel on $(M,\bar g)$ with $\mathrm{II}(X,\cdot)=0$. Consequently the tangential Lee form $\vartheta$ is $\bar g$-parallel, with constant length $|\vartheta|=|\theta|/4$ (respectively $|\theta|/3$).
\item[(ii)] The universal cover of $(M,\bar g)$ splits isometrically as $\R\times\widetilde L$. Locally $M$ is the cone over a three-dimensional submanifold $L$ of the fibre $Y$, and $\bar g=dt^2+g_L$. $M$ fibres over the circle, and $\chi(M)=\tau(M)=q(M)=0$.
\item[(iii)] In Theorems~\ref{thm:lcp} and~\ref{thm:G2-lcp},
\[
 \E(\bar g)=\E^\natural-2(\vartheta\otimes\vartheta)_0,\qquad
 s_{\bar g}=s^\natural+6|\vartheta|^2,\qquad
 |\bar{\mathcal C}^-|^2=\tfrac34|\vartheta|^4,
\]
and the normal (half-)connection satisfies $\int_M|F^+|^2=\int_M|F^-|^2=\tfrac14\int_M|\E^\natural|^2$.
\end{enumerate}
\end{theorem}
\begin{proof}
Put $V=\theta^\sharp$, which is parallel on $N$. For any ambient vector field along $M$,
\[
 \sum_i\ip{\widetilde\nabla_{e_i}V}{e_i}=\operatorname{div}_M(V^T)-\ip{V}{\bar H}.
\]
The left-hand side vanishes, and Lemma~\ref{lem:H} gives $\operatorname{div}_M(V^T)=-c|V^\perp|^2$. Integration over the closed manifold $M$ yields $V^\perp=0$. Hence $X$ is tangent to $M$. Since $0=\widetilde\nabla_ZX=\nabla^M_ZX+\mathrm{II}(Z,X)$ for $Z\in TM$, both terms vanish, which proves (i).

A parallel unit vector field on a complete manifold gives the de Rham splitting $\widetilde M=\R\times\widetilde L$. Locally the leaves of $X^\perp$ lie in level sets of $t$, so $M$ is locally the flow-out of $L\subset Y$ along $\partial_t$, that is, a cone. The closed nowhere-vanishing one-form $X^\flat$ makes $M$ fibre over $S^1$ by Tischler's theorem \cite{Tischler}. The nowhere-zero field $X$ gives $\chi(M)=0$. The curvature operator of $M$ annihilates $X$, so it takes values in $\Lambda^2(X^\perp)$; then the Pontryagin form $\tr(R\wedge R)$ involves only two-forms on a rank-three bundle and vanishes, giving $\tau(M)=0$.

For (iii), insert $\bar\nabla\vartheta=0$ into \eqref{eq:lcp-E}, \eqref{eq:lcp-s}, and \eqref{eq:lcp-C}; then $|(\vartheta\otimes\vartheta)_0|^2=\tfrac34|\vartheta|^4$. The last identity follows from \eqref{eq:chern-weil} with $q(M)=0$ and from Theorem~\ref{thm:lcp}(i).
\end{proof}

\begin{remark}
Theorem~\ref{thm:tangent}(i) is the calibrated analogue of a known phenomenon in Vaisman geometry, where compact complex submanifolds are tangent to the Lee field; see Ornea--Verbitsky \cite{OV}. Here the calibration replaces holomorphicity, and the proof uses only minimality for the local parallel metrics.
\end{remark}

In particular, Theorem~\ref{thm:lcp-rigidity} applies with $\vartheta\neq0$. A closed Cayley or coassociative four-fold with flat normal (half-)connection in such an $N$ is never Einstein. The next result determines all of them.

\begin{theorem}[Classification]\label{thm:classification}
In the situation of Theorem~\ref{thm:tangent}, assume in addition that the normal half-connection $\bar A_\nu$ (Cayley case), respectively the normal connection $\bar\nabla^\perp$ (coassociative case), is flat. Then $L$ has constant curvature one and $(\widetilde M,\bar g)$ is isometric to $\R\times S^3$ with the product of the standard metrics. Moreover
\[
 M\cong(\R\times S^3/K)/\langle(t,y)\mapsto(t+T,Ay)\rangle,
\]
where $K\subset SO(4)$ is a finite group acting freely on $S^3$, $T>0$, and $A$ is an isometry of $S^3/K$. In particular $M$ is diffeomorphic to a mapping torus of an isometry of a spherical space form, and it is finitely covered by $S^1\times S^3$. Conversely, the Hopf examples of Section~\ref{sec:hopf} and Example~\ref{ex:G2-hopf} are of this form.
\end{theorem}
\begin{proof}
By Theorem~\ref{thm:lcp}(i), respectively Theorem~\ref{thm:G2-lcp}, flatness gives $\E^\natural=0$ and $s^\natural=0$. Thus the local cone metrics $dr^2+r^2g_L$ on $M$ are Ricci-flat. For a cone over a three-manifold this means $\Ric_{g_L}=2g_L$, so $L$ has constant curvature one. Conversely, such cones are flat, so their normal (half-)connection is flat. The factor $\widetilde L$ is complete and simply connected, hence isometric to the round $S^3$.

The deck group $\Gamma=\pi_1(M)$ acts on $\R\times S^3$ by isometries preserving the lift of $X=\partial_t$. Hence $\Gamma\subset\R\times O(4)$, acting by $(t,y)\mapsto(t+c(\gamma),A_\gamma y)$. The image $c(\Gamma)\subset\R$ is discrete. Indeed, if $c(\gamma_n)\to0$ with $\gamma_n$ distinct, a subsequence of $A_{\gamma_n}$ converges in the compact group $O(4)$, and then $\gamma_n\gamma_{n+1}^{-1}$ accumulates at the identity, contradicting discreteness of $\Gamma$. By cocompactness $c(\Gamma)=T\mathbb Z$ with $T>0$. The kernel $K=\Gamma\cap(\{0\}\times O(4))$ is finite and acts freely on $S^3$. A finite group acting freely on $S^3$ contains no orientation-reversing isometry, since such an element of $O(4)$ has eigenvalue $1$; hence $K\subset SO(4)$. This gives the stated quotient, with $A$ induced by any $\gamma$ satisfying $c(\gamma)=T$.

Finally, $\operatorname{Isom}(S^3/K)$ is a compact Lie group with finitely many components. Some power $A^m$ therefore lies in the identity component, so the $m$-fold cyclic cover of $M$ is diffeomorphic to $S^1\times S^3/K$, which is covered by $S^1\times S^3$.
\end{proof}

\begin{remark}
In the coassociative case the hypothesis concerns the whole normal bundle, so Theorem~\ref{thm:classification} classifies the closed coassociative four-folds with flat normal bundle in compact, non-globally-conformal, locally conformally parallel $G_2$ manifolds. In the Cayley case only $\bar A_\nu$ is assumed flat. When $N$ is the Hopf manifold $S^1\times S^7$, the fibre is the round $S^7$, and the Gauss equation (as in the remark following Section~\ref{sec:hopf}) shows that $L$ is locally a totally geodesic great $S^3$. For other nearly parallel $G_2$ fibres $Y$, constant-curvature-one associatives need not be totally geodesic, and their existence is a separate question.
\end{remark}

\begin{example}[An Einstein four-fold with non-self-dual normal curvature]\label{ex:HL}
Theorem~\ref{thm:tangent} also yields examples in the opposite direction. On $\mathbb C^4=\R^8$ use the flat $\Spin(7)$ form $\tfrac12\omega^2+\operatorname{Re}(dz_1\wedge\dots\wedge dz_4)$, which is linearly equivalent to \eqref{eq:standard}. Let $C$ be the Harvey--Lawson special Lagrangian cone over the flat torus
\[
 L=\bigl\{\tfrac12(e^{i\phi_1},\dots,e^{i\phi_4}):\phi_1+\dots+\phi_4\equiv0\bigr\}\subset S^7
 \qquad\text{\cite{HL}}.
\]
Special Lagrangian four-folds are Cayley, and $C$ is dilation invariant. Hence $M=(C\setminus\{0\})/\langle x\mapsto e^Tx\rangle\cong T^4$ is a closed Cayley four-fold in the Hopf manifold $S^1\times S^7$, with $\bar g=dt^2+g_L$ flat. Thus $\bar g$ is Ricci-flat, hence Einstein. Nevertheless $\vartheta=-dt\neq0$, and Theorem~\ref{thm:tangent}(iii) gives
\[
 \E^\natural=2(dt\otimes dt)_0,\qquad s^\natural=-6,\qquad
 |F^-_{\bar A_\nu}|^2=\tfrac34,\qquad |F^+_{\bar A_\nu}|^2=\tfrac34 .
\]
So in the locally conformally parallel setting, neither implication between ``$\bar g$ Einstein'' and ``$F^-_{\bar A_\nu}=0$'' survives. The Hopf four-fold has $F^-_{\bar A_\nu}=0$ but is not Einstein; this torus is Einstein with $F^-_{\bar A_\nu}\neq0$. In both cases the discrepancy is exactly the term $2(\vartheta\otimes\vartheta)_0$.
\end{example}

\section{Examples and separation of the hypotheses}\label{sec:examples}

\subsection{Flat tori and a nonflat Ricci-flat example}

A coordinate Cayley torus $\T^4\subset\T^8$, equipped with the product spin structure admitting parallel spinors, has $\Fnu=0$, $s=0$, and a zero mode. It realizes the zero-energy case of Proposition~\ref{prop:energy}.

A nonflat example is $M=S\times\{p\}\subset S\times\T^4$, where $S$ is a K3 surface with a Ricci-flat K\"ahler metric and the ambient product is given its Calabi--Yau $\Spin(7)$ structure. The complex surface $M$ is Cayley. Its entire normal connection is flat, but its induced metric is nonflat. In the complex orientation, $W^+=0$, $\Ric=0$, and
\[
 2\chi(S)+3\tau(S)=2\cdot24+3\cdot(-16)=0.
\]
This shows that flat normal connection forces local hyperk\"ahler geometry, not a flat induced metric.

\subsection{A compact non-Einstein Cayley four-fold with a Dirac zero mode}

Let $S$ be a projective K3 surface, $C\subset S$ a smooth holomorphic curve of genus $g\geq2$, and $E_1,E_2$ elliptic curves with flat metrics. Put
\[
 N=S\times E_1\times E_2,\qquad
 M=C\times E_1\times\{p\}.
\]
Choose a Ricci-flat K\"ahler metric on $S$ and use the product Calabi--Yau structure on $N$. Its Cayley form is $\Omega=\frac12\omega_N^2+\operatorname{Re}\Theta$, for a normalized parallel holomorphic volume form $\Theta$. Since $M$ is a complex surface, $\Theta|_M=0$ and $\frac12\omega_N^2|_M=\vol_M$, so it is Cayley.

Let $K$ be the Gaussian curvature of the induced metric on $C$. For the product metric on $M$,
\begin{equation}\label{eq:product-curv}
 s=2K,\qquad |\E|^2=K^2,\qquad |W^+|^2=\tfrac16K^2.
\end{equation}
Indeed, the Ricci eigenvalues are $K,K,0,0$, and the self-dual Weyl eigenvalues of the K\"ahler surface are $s/6,-s/12,-s/12$.

The product is not Einstein: the elliptic factor would force the Einstein constant to vanish, whereas Gauss--Bonnet gives $\int_CK\,dA=4\pi(1-g)\ne0$. On the other hand, Proposition~\ref{prop:parallel} gives a canonical Dirac zero mode. The surface product is spin, so the curvature cancellation described in Section~\ref{sec:spinors} applies as well. Thus the canonical zero mode does not imply Einstein geometry.

The half-connection is genuinely nonflat. With $A_E=\operatorname{Area}(E_1)$ and $A_C=\operatorname{Area}(C)$, equations~\eqref{eq:main-defect}, \eqref{eq:main-plus}, and \eqref{eq:product-curv} give
\begin{equation}\label{eq:product-energy}
 \mathcal E_\nu(M)=\tfrac{A_E}{2}\int_CK^2\,dA
 \geq8\pi^2(g-1)^2\frac{A_E}{A_C}>0.
\end{equation}
The inequality follows from Cauchy--Schwarz and Gauss--Bonnet. Both $\chi(M)$ and $\tau(M)$ vanish, so the normal half-connection has zero Pontryagin number despite its positive energy. The lower bound in \eqref{eq:product-energy} is stronger here than the purely topological bound \eqref{eq:top-bound}. Equality in its Cauchy--Schwarz step would require $K$ constant; no existence of that equality case for the chosen K3 embedding is asserted.

\subsection{Self-duality is weaker than flatness}

The Bryant--Salamon complete $\Spin(7)$ metric on the appropriate real rank-four spinor bundle over the round $S^4$ has a Cayley zero section \cite{BS}. Give that zero section its calibrated orientation. Its round induced metric has $\E=0$ and $s>0$. Proposition~\ref{thm:main} implies
\[
 \Fnu^-=0,\qquad |\Fnu^+|^2=s^2/48>0.
\]
Thus the normal half-connection is self-dual but not flat. Since $\chi(S^4)=2$ and $\tau(S^4)=0$, its energy is $8\pi^2$ in normalization~\eqref{eq:norm}. This realizes an Einstein case with curved normal half-connection.

\subsection{A conformal torus and the torsion correction}\label{sec:torus}

Start with the standard Cayley torus $M=\T^4\subset\T^8$ and let
\[
 u(x)=\varepsilon\cos(2\pi x^1),\quad\varepsilon>0,\qquad
 \bar g=e^{2u}g_0,\quad \bar\Omega=e^{4u}\Omega_0.
\]
The four-form is admissible and $M$ remains pointwise Cayley, but
\[
 d\bar\Omega=4e^{4u}du\wedge\Omega_0
\]
is not identically zero. All normal derivatives of $u$ vanish along $M$, so the conformal mean-curvature transformation shows that $M$ remains minimal. This does not make $\bar\Omega$ torsion-free or closed.

The normal fields $\bar e_A=e^{-u}e_A$, $A=5,\ldots,8$, are parallel for the new normal connection: the normal part of $\bar\nabla_Xe_A$ is $X(u)e_A$, which cancels the derivative of $e^{-u}$. Hence even the full normal connection is flat. Nevertheless the induced metric $e^{2u}g_{\T^4}$ is not Einstein. Using $\Delta=\operatorname{div}\operatorname{grad}$, its scalar curvature is
\[
 \bar s=-6e^{-2u}(\Delta u+|du|^2).
\]
At $x^1=0$ this is $24\pi^2\varepsilon e^{-2\varepsilon}>0$, whereas at $x^1=1/2$ it is $-24\pi^2\varepsilon e^{2\varepsilon}<0$. Thus it is nonconstant. The torsion-free conclusion of Corollary~\ref{cor:flat} fails, exactly as permitted by \eqref{eq:torsion-defect}; here $\bar\E$ is measured entirely by $\Cdef^-$.

We can compute the integrated defect explicitly when every coordinate has period one. Put $p=v'(x^1)$ and $q=v''(x^1)$. In the original flat orthonormal frame,
\[
 S_v=\operatorname{diag}\left(\frac34(q-p^2),
 -\frac14(q-p^2),-\frac14(q-p^2),-\frac14(q-p^2)\right).
\]
Thus $|S_v|_{g_0}^2=\frac34(q-p^2)^2$ and \eqref{eq:compact-defect} becomes
\[
 \int_{\T^4}|\bar\E|_{\bar g}^2\,d\vol_{\bar g}
 =3\int_0^1(v''-(v')^2)^2\,dx^1.
\]
The mixed term integrates to zero, since
$\int_0^1v''(v')^2\,dx^1=\frac13[(v')^3]_0^1=0$.
For $v=\varepsilon\cos(2\pi x^1)$ the remaining sine and cosine integrals yield
\begin{equation}\label{eq:torus-exact}
 \int_{\T^4}|\bar\E|_{\bar g}^2\,d\vol_{\bar g}
 =24\pi^4\varepsilon^2+18\pi^4\varepsilon^4.
\end{equation}
The normal half-connection energy is zero throughout this family, whereas the torsion correction has energy
\[
 \int_{\T^4}|\bar{\mathcal C}^{-}|_{\bar g}^2\,d\vol_{\bar g}
 =6\pi^4\varepsilon^2+\frac92\pi^4\varepsilon^4.
\]
These formulas exhibit explicitly why the torsion-free normal energy identity cannot be extended by omitting its correction.

\subsection{The Hopf manifold \texorpdfstring{$S^1\times S^3\subset S^1\times S^7$}{S1xS3 in S1xS7}}\label{sec:hopf}

Fix $T>0$ and let $\Gamma\cong\mathbb Z$ be generated by $x\mapsto e^Tx$ on $\R^8\setminus\{0\}$, which carries the flat structure $(g_0,\Omega_0)$ of \eqref{eq:standard}. With $r=|x|$ and $t=\log r$ put
\[
 \bar g_N=r^{-2}g_0=dt^2+g_{S^7},\qquad \bar\Omega=r^{-4}\Omega_0 .
\]
Both are $\Gamma$-invariant and descend to $N=(\R^8\setminus\{0\})/\Gamma\cong S^1\times S^7$. Since $d\bar\Omega=-4\,dt\wedge\bar\Omega$, the structure is locally conformally parallel with Lee form $\theta=-4\,dt$, which is closed but not exact. Let
\[
 M=\bigl((\R^4\times\{0\})\setminus\{0\}\bigr)/\Gamma\cong S^1\times S^3 .
\]
It is pointwise Cayley, totally geodesic, and $\bar g=dt^2+g_{S^3}$ with $S^3$ the unit sphere. Its tangential Lee form is $\vartheta=-dt$, which is $\bar g$-parallel.

\emph{The normal connection is flat with trivial holonomy.} The fields $re_A$, $A=5,\dots,8$, are $\Gamma$-invariant, $\bar g$-orthonormal, and $\bar\nabla^\perp$-parallel by the first formula in the proof of Theorem~\ref{thm:conformal} with $u=-t$. In particular $F_{\bar A_\nu}=0$, $\E^\natural=0$ and $s^\natural=0$.

\emph{The induced metric is not Einstein.} Its Ricci eigenvalues are $0,2,2,2$, so $s_{\bar g}=6$ and
\[
 \E(\bar g)=\operatorname{diag}\bigl(-\tfrac32,\tfrac12,\tfrac12,\tfrac12\bigr),\qquad |\E(\bar g)|^2=3 .
\]
This agrees with \eqref{eq:lcp-E}: since $\bar\nabla\vartheta=0$, one gets $\E(\bar g)=-2(dt\otimes dt)_0$. Formula \eqref{eq:lcp-s} gives $s_{\bar g}=6|\vartheta|^2=6$, and \eqref{eq:lcp-C} gives $|\bar{\mathcal C}^-|^2=\tfrac34$. With $\vol(M)=2\pi^2T$,
\[
 \int_M|\E(\bar g)|^2\,d\vol_{\bar g}=6\pi^2T,\qquad
 \int_M s_{\bar g}\,d\vol_{\bar g}=12\pi^2T=6\|\vartheta\|^2_{L^2},
\]
in accordance with Theorem~\ref{thm:lcp-rigidity}. The same four-fold also appears as a coassociative submanifold of the $G_2$ Hopf manifold $S^1\times S^6$; see Example~\ref{ex:G2-hopf}.

\emph{No globally conformal description exists.} A compact Ricci-flat metric on $S^1\times S^3$ would have a parallel harmonic one-form by Bochner's theorem, so its universal cover would split as $\R\times K$ with $K$ a complete simply connected Ricci-flat, hence flat, three-manifold. Then $\widetilde M\cong\R^4$, contradicting $\widetilde M\cong\R\times S^3$. Thus $S^1\times S^3$ carries no Ricci-flat metric, and Corollary~\ref{cor:compact-conformal} cannot apply. This is the situation covered only by Theorem~\ref{thm:lcp-rigidity}.

\begin{remark}
The same construction applies to any associative submanifold $L^3$ of the nearly parallel $G_2$ sphere $S^7$: the cone over $L$ is Cayley in $\R^8$, so $M_L=S^1\times L$ is a compact Cayley four-fold in $S^1\times S^7$ with $\bar g=dt^2+g_L$ and $\vartheta=-dt$; see Lotay \cite{Lotay} for many examples of $L$. Formula \eqref{eq:lcp-E} then reads $\E(\bar g)=\E^\natural-2(dt\otimes dt)_0$, where $\E^\natural$ is the trace-free Ricci tensor of the cone. The normal half-connection can be flat only if the cone is Ricci-flat, that is, if $L$ has constant curvature one; since $L$ is minimal in $S^7$, the Gauss equation $s_L=6-|\mathrm{II}_L|^2$ then forces $L$ to be totally geodesic. Thus the Hopf example is the only flat member of this family. For other $L$, the decomposition \eqref{eq:lcp-E} separates the cone contribution, controlled by $F^-_{\bar A_\nu}$, from the Lee-form contribution.
\end{remark}

\section{A spinorial distinction}\label{sec:spinors}

Return to a torsion-free ambient $\Spin(7)$ structure and its associated unit parallel real spinor $\eta$. Let $\mathbb S=\Sigma N|_M$ be the restricted complex spinor bundle, and lift the metric connection $\nabla^\oplus$ to $\mathbb S$, using the spin conventions of \cite{LM}. This construction is available even if $TM$ and $\nu$ are not separately spin. If $M$ is spin and compatible structures are chosen, then
\[
 \mathbb S\simeq\Sigma M\otimes\Sigma\nu.
\]
An ambient spin structure alone does not imply that $M$ is spin: the Whitney formula only gives $w_2(TM)=w_2(\nu)$.

Let $\omega_\nu=e_5\cdot e_6\cdot e_7\cdot e_8$ and choose the tangent Clifford action
\[
 c(X)=X\cdot\omega_\nu,
 \qquad D_\nu=\sum_{i=1}^4c(e_i)\nabla^\oplus_{e_i}.
\]
The normal volume element is parallel for $\nabla^\oplus$, and $c$ satisfies the tangent Clifford relations. We use the mean curvature convention $H=\sum_i\mathrm{II}(e_i,e_i)$. The spinorial Gauss formula gives
\[
 \widetilde D=D^{\oplus}_{\mathrm{amb}}-\tfrac12H\cdot,
 \qquad D^{\oplus}_{\mathrm{amb}}=\sum_i e_i\cdot\nabla^\oplus_{e_i}.
\]
Thus for minimal $M$, $D_H=\omega_\nu\widetilde D=D_\nu$, up to the harmless overall sign arising from the normal-volume convention \cite{GM}.

\begin{proposition}\label{prop:parallel}
On a Cayley four-fold in a torsion-free $\Spin(7)$ manifold,
\[
 \nabla^\oplus\eta=0,\qquad D_\nu\eta=0.
\]
In particular, if $M$ is closed, its submanifold Dirac operator has a nonzero kernel.
\end{proposition}
\begin{proof}
By Lemma~\ref{lem:J}, the mixed component of $\Omega|_{TN|_M}$ is parallel for $\nabla^\oplus$. The pure components are the tangent and normal volume forms, which are also parallel. The odd components vanish identically. Therefore $\nabla^\oplus\Omega=0$ as a section of $\Lambda^4(TN|_M)^*$.

In a local spin frame adapted to $\Omega$, the connection form of $\nabla^\oplus$ is consequently $\mathfrak{spin}(7)$-valued. This Lie algebra annihilates the defining spinor. The canonical section $\eta$ is therefore parallel for $\nabla^\oplus$. Contracting its covariant derivative proves $D_\nu\eta=0$. The Cayley calibration is closed, so $M$ is minimal, and the preceding Gauss formula identifies this with a zero mode of $D_H$.
\end{proof}

The assertion concerns the restricted ambient spinor and the tangent--normal product connection, not an arbitrary untwisted spinor on $M$. It is compatible with a nonflat normal connection and a non-Einstein induced metric.

If compatible intrinsic and normal spin structures are chosen, the twisted Schr\"odinger--Lichnerowicz formula \cite{LM} reads
\[
 D_\nu^2=(\nabla^\oplus)^*\nabla^\oplus+\frac{s}{4}+\mathscr R_\nu,
 \qquad
 \mathscr R_\nu=\frac12\sum_{i,j}c(e_i)c(e_j)
 (\Id\otimes R^{\Sigma\nu}_{e_i,e_j}).
\]
The parallel section therefore satisfies
\[
 (s/4+\mathscr R_\nu)\eta=0.
\]
This is a cancellation on a specific section, not a positivity assertion for the curvature endomorphism. General eigenvalue estimates for spin submanifolds are developed in \cite{GM}; we do not derive a new estimate by specializing them to dimension four and zero mean curvature. Moreover, the full restricted spinor operator is not the normal deformation operator in McLean's theory \cite{McLean}. No deformation rigidity follows merely from the displayed zero mode.

\begin{remark}[The equality case of Dirac eigenvalue estimates]\label{rem:dirac-equality}
For a compact spin submanifold with flat normal bundle, Hijazi--Zhang \cite{HZ} and Eker \cite{Eker} prove lower bounds for the submanifold Dirac operator $D_H$ whose equality case forces the submanifold to be Einstein; Eker's bound also involves the trace of the energy--momentum tensor. For a Cayley four-fold in a torsion-free $\Spin(7)$ manifold, Corollary~\ref{cor:flat} shows that flatness of the normal bundle \emph{alone} already gives $\Ric=0$ and local hyperk\"ahler geometry. In the Cayley case the equality hypothesis in these rigidity statements is therefore redundant, and their conclusion improves from Einstein to Ricci-flat. This is a feature of the Cayley condition, transmitted by the isometry $\J$. For general spin submanifolds the spectral hypothesis is essential. Conversely, Section~\ref{sec:examples} shows that a nonflat normal bundle allows non-Einstein Cayley four-folds with a harmonic spinor. Section~\ref{sec:hopf} shows that once the ambient structure is only locally conformally parallel, flatness of the normal bundle no longer forces Einstein geometry.
\end{remark}

\section{Further directions}

The conformal calculation identifies a specific limitation of normal-curvature rigidity: the normal connection and its four-dimensional energy survive conformal rescaling, while the Einstein defect changes through $S_v$. In the compact Ricci-flat case this separates every nonconstant global rescaling from Einstein geometry. Formula~\eqref{eq:torus-exact} gives an explicit quantitative instance. Theorem~\ref{thm:lcp-rigidity} extends this to locally conformally parallel structures, where the separation is measured by the tangential Lee form and its total scalar curvature identity. Theorem~\ref{thm:classification} leaves open which nearly parallel $G_2$ manifolds $Y$, other than the round $S^7$, contain associative submanifolds of constant curvature one invariant under a homothety-generating isometry. Equivalently, the open question is which compact locally conformally parallel $\Spin(7)$ manifolds other than Hopf quotients carry the four-folds of Theorem~\ref{thm:classification}.

For a general admissible $\Spin(7)$ structure, the one-form $a$ in Section~\ref{sec:torsion} is determined by the tangent derivative of the mixed Cayley form. In Fern\'andez's classification \cite{Fernandez}, $\Spin(7)$ structures have two intrinsic-torsion classes, $\mathcal W_8$ (the Lee form) and $\mathcal W_{48}$. Section~\ref{sec:lcp} treats the locally conformally parallel part of $\mathcal W_8$. Expressing $d_{A_T}a+a\wedge a$ through the $\mathcal W_{48}$ component, for instance for balanced structures, is a further problem. It would be needed for estimates in terms of ambient torsion and its derivatives rather than the connection difference itself.

For $G_2$ structures, Section~\ref{sec:G2} likewise treats only the locally conformally parallel part of the torsion. Coclosed and nearly parallel structures, whose torsion is not of Lee-form type, would require the general correction $\mathcal C$ of Section~\ref{sec:torsion} to be computed in terms of the torsion forms $\tau_0,\tau_1,\tau_2,\tau_3$.

The canonical parallel restricted spinor addresses only the zero spectrum. A positive spectral-gap estimate on its orthogonal complement, or a criterion for vanishing of the Cayley deformation space, requires additional analysis and does not follow from the curvature identities proved here.


\begin{thebibliography}{99}
\bibitem{AS}
S.~Akbulut and S.~Salur,
\emph{Calibrated manifolds and gauge theory},
arXiv:math/0402368, version~9 (2007).
\url{https://arxiv.org/abs/math/0402368}.

\bibitem{AHS}
M.~F.~Atiyah, N.~J.~Hitchin, and I.~M.~Singer,
\emph{Self-duality in four-dimensional Riemannian geometry},
Proc. Roy. Soc. London Ser. A \textbf{362} (1978), no.~1711, 425--461.
\href{https://doi.org/10.1098/rspa.1978.0143}{doi:10.1098/rspa.1978.0143}.

\bibitem{Besse}
A.~L.~Besse,
\emph{Einstein Manifolds},
Ergebnisse der Mathematik und ihrer Grenzgebiete (3), vol.~10,
Springer-Verlag, Berlin, 1987.

\bibitem{BS}
R.~L.~Bryant and S.~M.~Salamon,
\emph{On the construction of some complete metrics with exceptional holonomy},
Duke Math. J. \textbf{58} (1989), no.~3, 829--850.

\bibitem{Ejiri}
N.~Ejiri,
\emph{Totally real submanifolds in a 6-sphere},
Proc. Amer. Math. Soc. \textbf{83} (1981), no.~4, 759--763.

\bibitem{Eker}
S.~Eker,
\emph{Some estimates on the spin-submanifolds},
Turkish J. Math. \textbf{48} (2024), no.~1, 1--14.
\href{https://doi.org/10.55730/1300-0098.3487}{doi:10.55730/1300-0098.3487}.

\bibitem{Fernandez}
M.~Fern\'andez,
\emph{A classification of Riemannian manifolds with structure group Spin(7)},
Ann. Mat. Pura Appl. (4) \textbf{143} (1986), 101--122.

\bibitem{Gauduchon}
P.~Gauduchon,
\emph{La 1-forme de torsion d'une vari\'et\'e hermitienne compacte},
Math. Ann. \textbf{267} (1984), 495--518.

\bibitem{GM}
N.~Ginoux and B.~Morel,
\emph{On eigenvalue estimates for the submanifold Dirac operator},
Internat. J. Math. \textbf{13} (2002), no.~5, 533--548.

\bibitem{HZ}
O.~Hijazi and X.~Zhang,
\emph{Lower bounds for the eigenvalues of the Dirac operator. Part II. The submanifold Dirac operator},
Ann. Global Anal. Geom. \textbf{20} (2001), 163--181.

\bibitem{HL}
R.~Harvey and H.~B.~Lawson, Jr.,
\emph{Calibrated geometries},
Acta Math. \textbf{148} (1982), 47--157.

\bibitem{Joyce}
D.~D.~Joyce,
\emph{Compact Manifolds with Special Holonomy},
Oxford Mathematical Monographs, Oxford University Press, Oxford, 2000.

\bibitem{IPP}
S.~Ivanov, M.~Parton, and P.~Piccinni,
\emph{Locally conformal parallel $G_2$ and $\Spin(7)$ manifolds},
Math. Res. Lett. \textbf{13} (2006), no.~2--3, 167--177.

\bibitem{KMM}
S.~Karigiannis and L.~Mart\'in-Merch\'an,
\emph{Extrinsic geometry of calibrated submanifolds},
Math. Z. (2024).
\href{https://doi.org/10.1007/s00209-024-03503-x}{doi:10.1007/s00209-024-03503-x}.

\bibitem{LM}
H.~B.~Lawson, Jr., and M.-L.~Michelsohn,
\emph{Spin Geometry},
Princeton Mathematical Series, vol.~38,
Princeton University Press, Princeton, NJ, 1989.

\bibitem{Lotay}
J.~D.~Lotay,
\emph{Associative submanifolds of the 7-sphere},
Proc. Lond. Math. Soc. (3) \textbf{105} (2012), no.~6, 1183--1214.

\bibitem{Lotay-S6}
J.~D.~Lotay,
\emph{Ruled Lagrangian submanifolds of the 6-sphere},
Trans. Amer. Math. Soc. \textbf{363} (2011), no.~5, 2305--2339.

\bibitem{McLean}
R.~C.~McLean,
\emph{Deformations of calibrated submanifolds},
Comm. Anal. Geom. \textbf{6} (1998), no.~4, 705--747.

\bibitem{OV}
L.~Ornea and M.~Verbitsky,
\emph{Principles of Locally Conformally K\"ahler Geometry},
arXiv:2208.07188.
\url{https://arxiv.org/abs/2208.07188}.

\bibitem{SV}
I.~M.~C.~Salavessa and A.~Pereira do Vale,
\emph{Cayley submanifolds of Calabi--Yau 4-folds},
arXiv:math/0408206, version~2 (2006).
\url{https://arxiv.org/abs/math/0408206}.
\bibitem{Tischler}
D.~Tischler,
\emph{On fibering certain foliated manifolds over $S^1$},
Topology \textbf{9} (1970), 153--154.

\bibitem{Y-lc}
E.~Yal\c{c}{\i}nkaya,
\emph{Deformations of locally conformal $\Spin(7)$ instantons},
arXiv:2511.09161 (2025).
\url{https://arxiv.org/abs/2511.09161}.
\end{thebibliography}
\end{document}